\documentclass[11pt,reqno]{amsproc}
\usepackage[T1]{fontenc}
\usepackage{lmodern}
\usepackage{amsmath,amssymb,amsthm,mathtools}
\usepackage[a4paper,margin=25mm]{geometry}
\usepackage{microtype}
\usepackage[hidelinks]{hyperref}
\usepackage{enumitem}
\usepackage{needspace}
\numberwithin{equation}{section}
\newtheorem{theorem}{Theorem}[section]
\newtheorem{proposition}[theorem]{Proposition}
\newtheorem{lemma}[theorem]{Lemma}
\newtheorem{corollary}[theorem]{Corollary}
\theoremstyle{definition}
\newtheorem{example}[theorem]{Example}
\theoremstyle{remark}
\newtheorem{remark}[theorem]{Remark}
\newcommand{\D}{\mathbb D}
\newcommand{\T}{\mathbb T}
\newcommand{\C}{\mathbb C}
\newcommand{\R}{\mathbb R}
\newcommand{\Z}{\mathbb Z}
\newcommand{\B}{\mathcal B}
\newcommand{\K}{\mathcal Q_{\varphi}}
\newcommand{\ip}[2]{\langle #1,#2\rangle}
\newcommand{\norm}[1]{\lVert #1\rVert}
\newcommand{\conj}{C_{\varphi}}
\newcommand{\kw}{k_w^{\varphi}}
\newcommand{\tkw}{\widetilde k_w^{\varphi}}
\DeclareMathOperator{\rank}{rank}
\DeclareMathOperator{\ran}{ran}
\DeclareMathOperator{\spanop}{span}
\DeclareMathOperator{\ADC}{ADC}
\DeclareMathOperator{\Rea}{Re}
\DeclareMathOperator{\Ima}{Im}
\setlist[enumerate]{leftmargin=*,itemsep=3pt,topsep=5pt}
\allowdisplaybreaks[1]
\title[Normal rank-one perturbations of compressed shifts]
{Normal rank-one perturbations of compressed shifts}
\author[Z. J. Jab{\l}o{\'n}ski]{Zenon Jan Jab{\l}o{\'n}ski}
\address{Zenon Jan Jab{\l}o{\'n}ski, Institute of Mathematics,
Jagiellonian University, {\L}ojasiewicza 6, 30-348 Krak{\'o}w, Poland}
\email{zenon.jablonski@uj.edu.pl}
\author[P. Pietrzycki]{Pawe{\l} Pietrzycki}
\address{Pawe{\l} Pietrzycki, Institute of Mathematics,
Jagiellonian University, {\L}ojasiewicza 6, 30-348 Krak{\'o}w, Poland}
\email{pawel.pietrzycki@uj.edu.pl}
\author[J. Sarkar]{Jaydeb Sarkar}
\address{Jaydeb Sarkar, Statistics and Mathematics Unit,
Indian Statistical Institute, Bangalore Centre, 8th Mile, Mysore Road,
RVCE Post, Bangalore 560059, India}
\email{jay@isibang.ac.in}
\author[J. Stochel]{Jan Stochel}
\address{Jan Stochel, Institute of Mathematics,
Jagiellonian University, {\L}ojasiewicza 6, 30-348 Krak{\'o}w, Poland}
\email{jan.stochel@uj.edu.pl}
\thanks{The research of the first, second, and fourth authors
was supported by the National Science Centre, Poland,
under OPUS grant no.~DEC-2024/55/B/ST1/00280.}
\date{September 25, 2026. Revised November 30, 2026}
\hypersetup{pdftitle={Normal rank-one perturbations of compressed shifts},
pdfauthor={Zenon Jan Jablonski, Pawel Pietrzycki, Jaydeb Sarkar, Jan Stochel},
pdfsubject={Classification of normal rank-one perturbations of compressed shifts}}
\begin{document}
\begin{abstract}
For each nonconstant inner function $\varphi$, we classify the normal
rank-one perturbations $S_\varphi+u\otimes v$ on its model space.
In dimension at least four, including infinite dimension, normality
forces contractivity and defect rank at most one. The threshold is
sharp for every Blaschke product of degree three. At defect rank one
in dimension at least two, we determine all possible defect lines
and the corresponding eigenvalues. Interior and boundary kernels
give two families of circles. At a zero of $\varphi$ the eigenvalue
is fixed and the Clark parameter is free. In each case we identify
the Clark model of the complementary unitary. We also give formulas
for the full-defect cases in dimensions two and three.
\end{abstract}
\maketitle

\section{Introduction}\label{sec:intro}

Let $\varphi$ be a nonconstant inner function on the unit disk $\D$.
Its model space and compressed shift are
\begin{equation}\label{eq:model}
 \K=H^2\ominus\varphi H^2,
 \qquad S=S_\varphi=P_{\K}T_z\big|_{\K},
\end{equation}
where $T_z$ is the unilateral shift on $H^2(\D)$ and $P_{\K}$ is
the orthogonal projection onto $\K$. Clark determined all unitaries
that differ from $S$ by an operator of rank one (see \cite{Cl72}).
We classify all normal operators on $\K$ of the form
\begin{equation}\label{eq:tensor}
 N=S+u\otimes v,\qquad (u\otimes v)f=\ip f v\,u,
 \qquad u,v\in\K\setminus\{0\}.
\end{equation}
Both vectors may vary. Inner products are linear in the first variable.
Write $\T=\partial\D$ and set
\[
 d=\dim\K,\qquad D=I-N^*N,\qquad r=\rank D .
\]

If $d\ge4$, including $d=\infty$, every normal $N$ in
\eqref{eq:tensor} is a contraction. A nonunitary $N$ then has a
simple eigenvalue $\lambda\in\D$ and is unitary on the orthogonal
complement of its eigenspace. The threshold is sharp for every
Blaschke product of degree three. In fact, one can prescribe any
zero of that product and any point outside $\overline\D$ as
eigenvalues of the same normal perturbation.

When $r=1$ and $d\ge2$, Theorem~\ref{thm:classification} identifies
the reducing line $\ran D$ as the span of a reproducing kernel or
its conjugate. An interior
kernel point $w$ with $\varphi(w)\ne0$ gives a circle of eigenvalues
in $\D$. A boundary kernel gives a circle tangent to $\T$, with its
point of tangency omitted. At a zero $w$ of $\varphi$, the eigenvalue
is $w$. Theorem~\ref{thm:rigidity} gives the possible defect ranks,
and Theorem~\ref{thm:explicit-spectral} identifies the unitary on
the orthogonal complement of the defect line.

For $w\in\D$ write $b_w(z)=(z-w)/(1-\bar w z)$. The canonical
conjugation on $\K$ is given by
\[
 (\conj f)(\zeta)=\varphi(\zeta)\overline\zeta\,\overline{f(\zeta)}
 \quad(\zeta\in\T\text{ a.e.}).
\]
The reproducing kernel at $w$ and its conjugate
$\tkw=\conj\kw$ are
\begin{equation}\label{eq:kernels}
 \kw(z)=\frac{1-\overline{\varphi(w)}\varphi(z)}{1-\overline wz},
 \qquad
 \tkw(z)=\frac{\varphi(z)-\varphi(w)}{z-w},
 \qquad r_w=\norm{\kw}=\norm{\tkw}.
\end{equation}
Write $\ADC(\varphi)$ for the points $w\in\T$ where $\varphi$ has a
unimodular nontangential limit and a finite angular derivative.
At these points the same kernel formulas hold and $r_w^2=|\varphi'(w)|$.

We use two representations in the classification. The first prescribes
a reducing eigenline $\C e$ and its eigenvalue $\lambda$. For $\|e\|=1$
and $\Delta=\lambda-\ip{Se}e\ne0$, set
\begin{equation}\label{eq:R-elambda}
 R_{e,\lambda}
 =\frac{((\lambda I-S)e)\otimes((\overline{\lambda} I-S^*)e)}
              {\lambda-\ip{Se}e}.
\end{equation}
With $Q_e=I-e\otimes e$, set
\begin{equation}\label{eq:finite-complement-intro}
 B_{e,\lambda}=Q_eS\big|_{e^\perp}
   +\frac{(Q_eSe)\otimes(Q_eS^*e)}{\Delta}
 \quad\text{on }e^\perp.
\end{equation}
Lemma~\ref{lem:schur} identifies $R_{e,\lambda}$ as the unique
rank-one perturbation with these data and $B_{e,\lambda}$ as the complementary
block. The second representation splits off a zero $w$ of
$\varphi=b_w\psi$ by means of the unitary map
$W_w:\C\oplus\mathcal Q_\psi\to\K$ given by
\begin{equation}\label{eq:W-intro}
 e_w(z)=\frac{\sqrt{1-|w|^2}}{1-\overline wz},
 \qquad W_w(\xi,f)=\xi e_w+b_w f
 \quad(\xi\in\C,\ f\in\mathcal Q_\psi).
\end{equation}
For a nonconstant inner function $\theta$, we parametrize its Clark
unitaries by
\begin{equation}\label{eq:clark-intro}
 U_\alpha^\theta=S_\theta+
 \frac{\alpha}{1-\overline{\theta(0)}\alpha}
 k_0^\theta\otimes\widetilde k_0^\theta,
 \qquad \alpha\in\T.
\end{equation}
For $T\in\B(\K)$ write $T^\natural=C_\varphi T^*C_\varphi$.

\begin{theorem}\label{thm:classification}
Let $\varphi$ be a nonconstant inner function and $d=\dim\K$. The
normal operators $N$ on $\K$ with $\rank(N-S)=1$ are precisely the
following, with defect rank $r=\rank(I-N^*N)$ as indicated.
\begin{enumerate}[label=\textup{(\roman*)}]
\item If $r=0$, then $N=U_\alpha^\varphi$ for some $\alpha\in\T$.

\item If $r=d=1$ and $w$ is the unique zero of $\varphi$, then
$S=wI$ and $N=\lambda I$ with
$\lambda\in\C\setminus(\T\cup\{w\})$.

\item If $r=1$ and $d\ge2$, the defect line $\ran D$ is
the eigenspace of a simple eigenvalue $\lambda\in\D$, and $N$ is
unitary on its orthogonal complement. In \textup{(a)} and \textup{(b)}
below, $N=S+R_{e,\lambda}$ and $\ran D=\C e$.
\begin{enumerate}[label=\textup{(\alph*)}]
\item For $w\in\D$ with $\varphi(w)\ne0$,
\[
 e\in\left\{\frac{\kw}{r_w},\frac{\tkw}{r_w}\right\},
 \qquad |b_w(\lambda)|=|\varphi(w)|.
\]
\item For $w\in\ADC(\varphi)$,
\[
 e=\frac{\kw}{r_w},\qquad
 \left|\lambda-\frac{r_w^2}{1+r_w^2}w\right|=\frac1{1+r_w^2}.
\]
\item At a zero $w$ of $\varphi$, write $\varphi=b_w\psi$. Then
$\lambda=w$. For each $\alpha\in\T$ the two realizations are $T$ and
$T^\natural$, where
\[
 T=W_w(wI_{\C}\oplus U_\alpha^\psi)W_w^* .
\]
Their eigenspaces at $w$ are $\C\kw$ and $\C\tkw$, respectively.
\end{enumerate}
Both circle conditions imply $\lambda\ne\ip{Se}e$.

\item If $r=d=2$, there are two families.
\begin{enumerate}[label=\textup{(\alph*)}]
\item $N=S+R_{e,\lambda}$, where $\|e\|=1$,
$\lambda\notin\T\cup\{\ip{Se}e\}$, and the eigenvalue of $B_{e,\lambda}$
lies off $\T$.
\item $N=T$ or $N=T^\natural$, where
$T=W_w(wI_{\C}\oplus\nu I_{\mathcal Q_\psi})W_w^*$ for a zero $w$ of
$\varphi$, $\psi=\varphi/b_w$, and $\nu\in\C\setminus\T$.
\end{enumerate}

\item If $r=d=3$, then $N=S+R_{e,\mu}$, where $\|e\|=1$,
$|\mu|>1$, and the two-dimensional operator $B_{e,\mu}$ is normal.
Then $\mu$ is the unique eigenvalue outside $\overline\D$
and $\ker(N-\mu I)=\C e$.
\end{enumerate}
Conversely, each admissible choice gives a normal rank-one perturbation
of $S$ with the indicated defect rank. Different choices can give the same operator.
\end{theorem}

Part \textup{(i)} is Clark's theorem (see \cite{Cl72}). The kernel
identities of Garcia and Putinar (see \cite[\S6.1]{GP06}), combined
with the rank-one unitary perturbation of the identity in \cite{BNN},
yield every point on the circle in \textup{(iii)(a)}. At a zero of
$\varphi$, compressing Stampfli's splitting of the unilateral shift
(see \cite[Theorem~2]{St84}) gives the conjugate-kernel realization
in \textup{(iii)(c)}.

The classification in Section~\ref{sec:families} proves that the lines
and eigenvalues in \textup{(iii)} exhaust the rank-one defect case
when $d\ge2$.
Parts \textup{(iv)} and \textup{(v)} describe full defect in dimensions
two and three. The next theorem determines which defect ranks and
inertia pairs occur for each fixed $\varphi$.

\begin{theorem}\label{thm:rigidity}
Let $N\in\B(\K)$ satisfy $\rank(N-S)=1$, and let $n_+$ and $n_-$ be
the dimensions of the positive and negative spectral subspaces of $D=I-N^*N$. Then
$n_+\le2$ and $n_-\le1$, so $r\le3$.

Assume now that $N$ is normal. Then
\[
 r\ge2\ \text{ or }\ \|N\|>1 \qquad\Longrightarrow\qquad d=r\le3 .
\]
In particular, in every dimension $d\ge4$, finite or infinite,
$N$ is a contraction of defect rank at most one.

If $r<d$, then either $N$ is unitary or
$r=1$ and, for a unit vector $e$ spanning $\ran D$,
\begin{equation}\label{eq:unitary-plus-one}
 N=\lambda I_{\C e}\oplus U,\qquad
 \lambda\in\D,\quad U\text{ unitary on }e^\perp,\quad
 D=(1-|\lambda|^2)e\otimes e .
\end{equation}
If $r=d$, the spectrum of $N$ is disjoint from $\T$. The indices
$n_+$ and $n_-$ count the eigenvalues in $\D$ and in
$\C\setminus\overline\D$, respectively, with multiplicity.
For full defect ($r=d$), the possible pairs are
\[
 \begin{array}{c|ccc}
 d & 1 & 2 & 3\\ \hline
 (n_+,n_-) & (1,0),\ (0,1) & (2,0),\ (1,1) & (2,1)
 \end{array}
\]
For each fixed $\varphi$, the attainable ranks are $0,1$ and, when
$d\in\{2,3\}$, also $d$. For $d\le3$, every pair listed for that
dimension occurs.
If $d=3$, any prescribed zero of $\varphi$ and any prescribed
$\mu\in\C\setminus\overline\D$ occur together as eigenvalues of
a normal perturbation of defect rank three.
\end{theorem}

In finite dimension the inertia bounds follow from Thompson's
singular-value interlacing theorem (see \cite{Th76}). For a normal contraction
$N$, the multiplicity estimate of Benhida and Timotin
(see \cite[Theorem~3.4(ii)]{BT00}) forces the unitary part $N|_{\ker D}$
to vanish when $r=2$, so $d=2$.
Section~\ref{sec:rigidity} obtains the dimension threshold for arbitrary
normal $N$ from the defect form on $\ker(N-S)$ and the strong stability
of $S$. Section~\ref{sec:lowdim} establishes attainability. In degree
three the construction uses the two-eigenvalue criterion of Bierly,
Garcia and Horn (see \cite[Theorem~10.1(a)]{BGH25}).
Remark~\ref{rem:hyperplane} treats
perturbations with a prescribed hyperplane of agreement.
For the related problem of normal completions of a nilpotent Jordan block of size $n\ge4$,
Kimsey and Woerdeman proved that every minimal completion is unitary
and has size $n+1$ (see \cite[Proposition~3.1]{KW08}).

Theorem~\ref{thm:classification}\textup{(iii)} identifies the defect line
and its eigenvalue $\lambda$. To describe the spectral measure of $N$,
we also need to identify the unitary on $e^\perp$. The kernel point $w$
in the classification determines the inner function in its Clark model.
In the disk this is the Schur iterate of $\varphi$ at $w$ (see
\cite{BKLO11}). At a boundary point we remove the Clark atom at $w$
and normalize the remaining measure, as in Julia reduction
(see \cite[\S3]{ALY12}). Section~\ref{sec:spectral} constructs the
intertwining isometry and determines the Clark parameter in each case.

Let $\sigma_\alpha^\theta$ be the Clark measure of an inner function
$\theta$ at $\alpha\in\T$, and let $V_\alpha^\theta$ denote the
corresponding Clark transform in \eqref{eq:clark-transform}.
Write $E_N$ for the spectral measure of $N$ and
$\mu_h^N(B)=\ip{E_N(B)h}h$.

\begin{theorem}\label{thm:explicit-spectral}
Fix a representation of $N$ in Theorem~\ref{thm:classification}\textup{(iii)}
with kernel point $w$, and put $t=\varphi(w)$. Write $\ran D=\C e$,
where $\|e\|=1$ and $Ne=\lambda e$ with $\lambda\in\D$. For the inner
function $\psi$ and the parameter $\alpha\in\T$ specified below, there
is an isometry $\Omega:L^2(\sigma_\alpha^\psi)\to\K$ with range
$e^\perp$ such that
\begin{equation}\label{eq:spectral-model-intro}
 N=\lambda(e\otimes e)+\Omega M_\zeta\Omega^* ,
\end{equation}
where $M_\zeta$ is multiplication by the coordinate function.
\begin{enumerate}[label=\textup{(\alph*)}]
\item If $w\in\D$, then $\psi=(b_t\circ\varphi)/b_w$.
For $t\ne0$ the parameter is $\alpha=-t/b_w(\lambda)$.
For $t=0$ one has $\lambda=w$, and $\alpha$ is the parameter of the
splitting in Theorem~\ref{thm:classification}\textup{(iii)(c)}.
\item If $w\in\ADC(\varphi)$, let $s=\ip{Se}e$ and
$M=\sigma_t^\varphi(\T)-r_w^{-2}$. Then $M>0$, and the pair
$(\psi,\alpha)$ is characterized by $\psi(0)=0$ and
\[
 \sigma_1^\psi=\frac{\sigma_t^\varphi-r_w^{-2}\delta_w}{M},
 \qquad
 \alpha=1+(1-\overline{\varphi(0)}\,t)M\frac{w-\lambda}{\lambda-s}.
\]
\end{enumerate}
The companion $N^\natural$ has kernel point $w$, eigenvector $C_\varphi e$
at $\lambda$ and the same pair $(\psi,\alpha)$.
\end{theorem}

By the spectral theorem, \eqref{eq:spectral-model-intro} gives, for
every Borel set $B\subseteq\C$ and $h\in\K$,
\begin{align}
 E_N(B)&=\chi_B(\lambda)(e\otimes e)
       +\Omega M_{\chi_{B\cap\T}}\Omega^*,\label{eq:spectral-pvm-intro}\\
 \mu_h^N&=|\ip h e|^2\delta_\lambda+|\Omega^*h|^2\sigma_\alpha^\psi .
 \label{eq:spectral-scalar-intro}
\end{align}

\section{Compressed shifts and Clark measures}\label{sec:prelim}

We identify $H^2$ with its boundary functions in $L^2(\T,m)$, where
$m$ is normalized Lebesgue measure. Recall that $\dim\K=d<\infty$
precisely when $\varphi$ is a Blaschke product of degree $d$
(see \cite{GR15,GMR16}). The proof of Proposition~\ref{prop:defect-bounds}
uses the strong stability of $S$ and its defect form. Both defect
operators are expressed in terms of the kernel at the origin and its
conjugate. Write
\begin{equation}\label{eq:kq}
 a=\varphi(0),\quad \delta=1-|a|^2,\quad
 k=k_0^\varphi=1-\overline a\varphi,\quad
 q=\widetilde k_0^\varphi=T_z^*\varphi=(\varphi-a)/z.
\end{equation}

\begin{lemma}\label{lem:cyclic}
For $f\in\K$,
\begin{equation}\label{eq:S-pointwise}
 Sf=zf-\ip f q\varphi,\qquad S^*f=(f-f(0))/z.
\end{equation}
The vectors $k$ and $q$ satisfy $\norm{k}^2=\norm{q}^2=\delta$, and
\begin{align}
 I-SS^*&=k\otimes k,& I-S^*S&=q\otimes q,\label{eq:defects}\\
 S^*k&=-\overline a q,& Sq&=-ak.\label{eq:crossdefects}
\end{align}
The operators $S$ and $S^*$ are strongly stable, with cyclic vectors
$k$ and $q$, respectively. If $d\ge2$, then $k,q$ are linearly
independent and $S$ is nonnormal.
\end{lemma}
\begin{proof}
Since $\K$ is invariant under $T_z^*$ and $zf\perp z\varphi H^2$ for
$f\in\K$, the compression of $T_z$ and its adjoint act as in
\eqref{eq:S-pointwise}. The reproducing property gives $k=P_{\K}1$,
$\ip f k=f(0)$ and $\|k\|^2=k(0)=\delta$. The canonical conjugation
satisfies $C_\varphi k=q$ and $C_\varphi S^*C_\varphi=S$, so $\|q\|=\|k\|$.
Projecting $T_zT_z^*f=f-f(0)$ onto $\K$ gives $I-SS^*=k\otimes k$,
and \eqref{eq:S-pointwise} gives $S^*k=-\bar a q$. Conjugation gives
the other two identities in \eqref{eq:defects}--\eqref{eq:crossdefects}
(see \cite[Lemmas~2.2 and~2.4]{Sa07}).

The restriction $S^*=T_z^*|_{\K}$ inherits strong stability from the
backward shift, and conjugation gives strong stability for $S$.
Sarason's cyclicity lemma gives the stated cyclic vectors
(see \cite[Lemma~2.3]{Sa07}). If $q\in\C k$, then $Sq=-ak$ makes
$\C k$ invariant under $S$. Cyclicity gives $\K=\C k$. Hence for
$d\ge2$ the two defect operators in \eqref{eq:defects} have
distinct ranges.
\end{proof}

We use the following kernel identities to derive the circle equations
in Section~\ref{sec:families}.

\begin{lemma}\label{lem:kernel-action}
For $w\in\D$,
\begin{align}
 S^*\kw&=\overline w\kw-\overline{\varphi(w)}q,&
 S\tkw&=w\tkw-\varphi(w)k,\label{eq:kernel-action}\\
 (I-\overline w S)\kw&=k,&
 r_w^2&=\frac{1-|\varphi(w)|^2}{1-|w|^2}.\label{eq:kernel-norm}
\end{align}
The three operator identities also hold for $w\in\ADC(\varphi)$.
At such a point,
\begin{equation}\label{eq:boundary-norm}
 r_w^2=|\varphi'(w)|,\qquad \tkw=\overline w\varphi(w)\kw .
\end{equation}
\end{lemma}
\begin{proof}
Sarason's Lemma~2.2(a) gives \eqref{eq:kernel-action}, and part~(b)
gives $(I-\bar w S)\kw=k$ for $w\ne0$ (see
\cite[Lemma~2.2, p.~496]{Sa07}). At $w=0$ the latter identity is
$k_0^\varphi=k$. Evaluating \eqref{eq:kernels} at $w$ gives
$r_w^2=\kw(w)$ and hence the norm formula in \eqref{eq:kernel-norm}.

At an Ahern--Clark point the interior kernels converge in norm
under nontangential approach (see \cite{AC70} and \cite[\S2.2]{Sa07}).
Passing to the limit gives the three operator identities, as in the
corollary to Sarason's Lemma~2.2 (see \cite[p.~496]{Sa07}). The radial
limit of the norm formula is $|\varphi'(w)|$. The boundary kernel
formulas in \eqref{eq:kernels} give $\tkw=\bar w\varphi(w)\kw$.
\end{proof}

\Needspace{6\baselineskip}
The point spectra of $S$ and $S^*$ determine the two possible scalar
lines in the splitting at a zero of $\varphi$.

\begin{lemma}\label{lem:eigenvectors}
Let $Z$ be the zero set of $\varphi$ in $\D$. Then
$\sigma_{\mathrm p}(S)=Z$ and $\sigma_{\mathrm p}(S^*)=\{\bar w:w\in Z\}$.
For each $w\in Z$,
\[
 \ker(S-wI)=\C\tkw,\qquad \ker(S^*-\bar wI)=\C\kw .
\]
\end{lemma}
\begin{proof}
Sarason's spectral description identifies the eigenvalues of $S$ with
the zeros of $\varphi$ and gives $\dim\ker(S-wI)=1$ at each zero
(see \cite[Lemma~2.5, pp.~497--498]{Sa07}). Since
$S\tkw=w\tkw$ by \eqref{eq:kernel-action}, $\tkw$ spans this kernel.
The conjugation $C_\varphi$ maps $\ker(S-wI)$ onto
$\ker(S^*-\bar wI)$ and $\tkw$ to $\kw$, giving both assertions for $S^*$.
\end{proof}

For prescribed $u,v$, part \textup{(i)} below tests normality on a
finite matrix. The corresponding contractivity problem has also been
studied (see \cite{BL76,LT16,LP26}). Part \textup{(ii)} identifies the
unitaries used both for defect rank zero and for the complementary
block at a zero of $\varphi$ in Theorem~\ref{thm:classification}.

\begin{proposition}\label{prop:normality-test}
\begin{enumerate}[label=\textup{(\roman*)}]
\item Let $u,v\in\K$, let $F:\C^6\to\K$ have columns
$k,q,S^*u,v,Sv,u$, and put $G=F^*F$. Then $S+u\otimes v$ is
normal if and only if $GJG=0$, where
\[
 J=\operatorname{diag}\left(1,-1,
 \begin{pmatrix}0&1\\1&\|u\|^2\end{pmatrix},
 \begin{pmatrix}0&-1\\-1&-\|v\|^2\end{pmatrix}\right).
\]
\item The unitaries at rank-one distance from $S$ are precisely
\begin{equation}\label{eq:clark-general}
 U_\alpha=S+\tau_\varphi(\alpha)k\otimes q,\qquad
 \tau_\varphi(\alpha)=\frac{\alpha}{1-\overline a\alpha},
 \qquad \alpha\in\T .
\end{equation}
If $d\ge2$, these are precisely the normal members of the family
$N_t=S+t k\otimes q$, $t\in\C$.
\end{enumerate}
\end{proposition}
\begin{proof}
For $N=S+u\otimes v$, expanding $N^*N-NN^*$ and using
\eqref{eq:defects} gives $N^*N-NN^*=FJF^*$. This operator maps into
$\ran F$ and vanishes on $(\ran F)^\perp$. It therefore vanishes if
and only if $F^*(FJF^*)F=GJG=0$.

Clark's theorem gives the unitaries in \textup{(ii)} (see \cite{Cl72}).
In Sarason's parametrization (see \cite[\S11.4, Theorem~B]{Sa07}),
$\beta=(\alpha-a)/(1-\bar a\alpha)$, so $(\beta+a)/\delta=\tau_\varphi(\alpha)$.
For $N_t$, \eqref{eq:defects} and \eqref{eq:crossdefects} give
\[
 I-N_t^*N_t=\rho(t)q\otimes q,\qquad
 I-N_tN_t^*=\rho(t)k\otimes k,\qquad
 \rho(t)=1+2\Rea(t\bar a)-\delta|t|^2 .
\]
For $d\ge2$ the vectors $k$ and $q$ are linearly independent by
Lemma~\ref{lem:cyclic}. Hence these defects coincide precisely when
$\rho(t)=0$, in which case $N_t$ is unitary.
\end{proof}

To identify the complementary unitary in Theorem~\ref{thm:explicit-spectral},
we need the Clark transform with its normalization at the origin. At a
boundary kernel point we will also use the mass of the corresponding atom.
For a nonconstant inner function $\theta$ and $\alpha\in\T$, define
the Clark measure $\sigma_\alpha^\theta$ by
\begin{equation}\label{eq:herglotz-clark}
 \frac{\alpha+\theta(z)}{\alpha-\theta(z)}
 =\int_\T\frac{\zeta+z}{\zeta-z}\,d\sigma_\alpha^\theta(\zeta)
       +i\Ima\frac{\alpha+\theta(0)}{\alpha-\theta(0)},\qquad z\in\D.
\end{equation}
We omit the superscript when $\theta=\varphi$.

\begin{lemma}\label{lem:clark-model}
Let $\theta$ be nonconstant and inner, and let $\alpha\in\T$.
\begin{enumerate}[label=\textup{(\roman*)}]
\item The Clark transform $V_\alpha^\theta:L^2(\sigma_\alpha^\theta)\to
\mathcal Q_\theta$ is unitary and satisfies
\begin{gather}
 (V_\alpha^\theta g)(z)=(1-\overline\alpha\theta(z))
       \int_\T\frac{g(\zeta)}{1-\overline\zeta z}\,
                       d\sigma_\alpha^\theta(\zeta),\label{eq:clark-transform}\\
 U_\alpha^\theta=V_\alpha^\theta M_\zeta(V_\alpha^\theta)^*,\qquad
 h_\alpha^\theta:=V_\alpha^\theta1
       =\frac{k_0^\theta}{1-\alpha\overline{\theta(0)}}.\label{eq:clark-model}
\end{gather}
The vector $h_\alpha^\theta$ is two-sided cyclic for $U_\alpha^\theta$ with scalar spectral
measure $\sigma_\alpha^\theta$ of mass $(1-|\theta(0)|^2)/|\alpha-\theta(0)|^2$.
For $U=U_\alpha^\theta$, $V=V_\alpha^\theta$, $h\in\mathcal Q_\theta$
and any Borel set $B\subseteq\C$, one has
\[
 E_U(B)=VM_{\chi_{B\cap\T}}V^*,\qquad
 \mu_h^U=|V^*h|^2\sigma_\alpha^\theta .
\]
\item The measure $\sigma_\alpha^\theta$ is singular with respect to $m$.
Its atoms are the points $\zeta\in\ADC(\theta)$ with $\theta(\zeta)=\alpha$,
and their masses are
\begin{equation}\label{eq:clark-atom}
 \sigma_\alpha^\theta(\{\zeta\})=\frac1{|\theta'(\zeta)|}.
\end{equation}
If $\theta$ is a finite Blaschke product of degree $n$, its $n$ atoms exhaust
the measure and their normalized kernels form an orthonormal eigenbasis.
For $g\in L^2(\sigma_\alpha^\theta)$, the nontangential boundary values
of $V_\alpha^\theta g$ agree with $g$ almost everywhere for $\sigma_\alpha^\theta$.
\end{enumerate}
\end{lemma}
\begin{proof}
Clark's spectral theorem gives \eqref{eq:clark-transform}, the
intertwining relation in \eqref{eq:clark-model}, singularity of $\sigma_\alpha^\theta$,
and the atom
criterion \eqref{eq:clark-atom} (see \cite[\S11]{Sa07} and \cite[\S8]{GR15}).
Taking real parts at $z=0$ in \eqref{eq:herglotz-clark} gives the
total mass. The spectral theorem applied to $VM_\zeta V^*$ gives the
formulas for $E_U$ and $\mu_h^U$. Substituting $g=1$ in \eqref{eq:clark-transform} and using
\eqref{eq:herglotz-clark} gives the formula for $h_\alpha^\theta$.
The constant function $1$ is two-sided cyclic for $M_\zeta$ and has
scalar spectral measure $\sigma_\alpha^\theta$. For a finite Blaschke
product of degree $n$, the equation $\theta(\zeta)=\alpha$ has $n$
distinct roots on $\T$. The normalized atom indicators form an
orthonormal basis because $\dim\mathcal Q_\theta=n$. Their images
under \eqref{eq:clark-transform} are the normalized kernels.

For $f=V_\alpha^\theta g$, Poltoratski's boundary theorem gives
$f/h_\alpha^\theta\to g$ nontangentially $\sigma_\alpha^\theta$-almost
everywhere (see \cite[Theorem~1.4]{Pol93}). By \eqref{eq:clark-model},
$h_\alpha^\theta\to1$ on the $\alpha$-level set carrying the measure.
For the radial formulation, see \cite[Theorem~8.9]{GR15}.
\end{proof}

\begin{remark}\label{rem:tto}
Theorem~\ref{thm:classification} also covers perturbations outside the
space of bounded truncated Toeplitz operators on $\K$
(see Example~\ref{ex:monomial}, including $\varphi(z)=z^3$, $\alpha=1$).
The Clark unitaries belong to this space since both $S=A_z^\varphi$
and $k\otimes q$ belong to it (see \cite[Theorem~5.1]{Sa07}).
Within this space, Chalendar and Timotin's criterion
(see \cite[Theorem~6.2]{CT14}) characterizes the normal operators
as those commuting with a Clark unitary or given by an affine function
of a self-adjoint truncated Toeplitz operator (see also \cite{Chu17,Se11}).
\end{remark}

\section{Defect bounds and prescribed reducing eigenlines}\label{sec:rigidity}

The inertia bounds and the action of a normal $N$ on $\ker D$ give
the necessary conditions in Theorem~\ref{thm:rigidity}. For
Theorem~\ref{thm:classification} we also need to recover the perturbation
from a prescribed reducing line and its eigenvalue.

\begin{proposition}\label{prop:defect-bounds}
Let $N$ satisfy $\rank(N-S)=1$. The positive and negative indices of
$D=I-N^*N$ satisfy $n_+\le2$ and $n_-\le1$. If $N$ is normal,
$\ker D$ reduces $N$ and $N|_{\ker D}$ is unitary. If, in addition,
$\ker D\ne\{0\}$, then $D\ge0$ and $\rank D\le1$.
\end{proposition}
\begin{proof}
Let $N=S+u\otimes v$ and put $E=\ker(N-S)=v^\perp$. Since $N$ and $S$
agree on $E$, the restriction of the defect form to $E$ is
\[
 \ip{Dx}{y}=\ip{x}{y}-\ip{Sx}{Sy}
            =\ip{x}{q}\ip{q}{y},\qquad x,y\in E .
\]
The negative and positive spectral subspaces of $D$ meet $E$ and
$E\cap q^\perp$ trivially, respectively. Their dimensions are
therefore at most one and two.

Now assume that $N$ is normal. Then $M=\ker D$ reduces $N$, and
$U=N|_M$ is unitary. If $M\subseteq E$, then $S|_M=U$, whence
$\|x\|=\|S^n x\|\to0$ for $x\in M$ by Lemma~\ref{lem:cyclic}.
Thus $M=\{0\}$. Otherwise $\K=E+M$, so every class modulo
$\ker D$ has a representative in $E$. The form of $D$ is then
positive semidefinite of rank at most one on all of $\K$.
\end{proof}

For normal perturbations the inertia bounds also control the spectrum
off $\T$, while the unitary part carries the remaining spectral measure.
\begin{remark}\label{rem:count}
Suppose $N$ is normal. The spectral theorem gives
$\ran D=E_N(\C\setminus\T)\K$. Thus the
spectrum of $N$ off $\T$ consists of at most two eigenvalues in $\D$
and at most one in $\C\setminus\overline\D$, counted with multiplicity.
In dimension three every noncontractive normal perturbation has $r=3$.
For contractive $N$, the theorem of Benhida and Timotin
(see \cite[Theorem~3.4(ii)]{BT00}) also gives singular spectral type
for $U=N|_{\ker D}$ and
$r+\operatorname{mult}(U)\le\dim\spanop\{q,v\}\le2$, since
$(S^*)^n\to0$ strongly and $\ran(I-S^*S)=\C q$. In particular,
if $r=1$ and $\ker D\ne\{0\}$, then $U$ is cyclic.
\end{remark}

When $N$ is normal and $r=1<d$, Proposition~\ref{prop:defect-bounds}
makes $\ran D=(\ker D)^\perp$ a reducing line. We now prescribe a reducing eigenline
$\C e$ and its eigenvalue $\lambda$. For $\|e\|=1$, the block entries
of $S$ relative to $\K=\C e\oplus e^\perp$ are
\begin{equation}\label{eq:block-data}
 P=e\otimes e,\quad Q=I-P,\quad s=\ip{Se}e,\quad
 b=QS^*e,\quad c=QSe,\quad A=QS\big|_{e^\perp}.
\end{equation}
Under the identification $(\xi,f)\mapsto\xi e+f$ we have
\[
 S=\begin{pmatrix}s&b^*\\c&A\end{pmatrix},
 \qquad b^*f=\ip f b.
\]
Write $k_e=\ip k e$.

\begin{lemma}\label{lem:schur}
Let $e\in\K$ be a unit vector, let $s,b,c,A$ be as in
\eqref{eq:block-data}, and suppose $\Delta=\lambda-s\ne0$. There is a
unique rank-one operator $R$ such that $\C e$ reduces $S+R$ and
$(S+R)e=\lambda e$. It is $R_{e,\lambda}$ from \eqref{eq:R-elambda},
and
\begin{equation}\label{eq:block-N}
 S+R_{e,\lambda}
 =\lambda I_{\C}\oplus\left(A+\frac{c\otimes b}{\Delta}\right).
\end{equation}
\end{lemma}
\begin{proof}
Put $H=\lambda I-S$. The conditions on $S+R$ are equivalent to
$Re=He$ and $R^*e=H^*e$. Since $\ip{He}e=\Delta\ne0$, any such
rank-one $R$ has range $\C He$. Pairing $Rf$ with $e$ gives
$Rf=\ip f{H^*e}He/\Delta$. Conversely, this formula gives both
prescribed actions. Its lower-right block is $c\otimes b/\Delta$
because $QHe=-c$ and $QH^*e=-b$.
\end{proof}

In finite dimension the identity $\lambda I-(S+R_{e,\lambda})
=H-HPH/\Delta$, with $H=\lambda I-S$, is Wedderburn's rank
reduction formula (see \cite[\S5.06, p.~69, (22)]{We34}).
For a defect of rank one at $\lambda\in\D$, the complementary block
in \eqref{eq:block-N} must be unitary. This requirement gives a
condition on the prescribed line.

\begin{lemma}\label{lem:common-defect}
Let $e\in\K$ be a unit vector and let $\lambda\in\D$ with
$\lambda\ne\ip{Se}e$. Then $B_{e,\lambda}$ is
unitary if and only if there exist $\gamma,\tau\in\C$ such that
\begin{equation}\label{eq:common-defect-line}
 k=\gamma e+\tau(\lambda I-S)e,\qquad |\gamma|^2=1-|\lambda|^2 .
\end{equation}
In this case $\C e$ is spanned by $\kw$ or $\tkw$ for some $w\in\D$,
or by $\kw$ for some $w\in\ADC(\varphi)$.
\end{lemma}
\begin{proof}
Write $B=B_{e,\lambda}$ and $T=S+R_{e,\lambda}=\lambda I_{\C e}\oplus B$.
By \eqref{eq:clark-intro}, $I_{\C e}\oplus B$ differs by finite
rank from the Clark unitary $U_1^\varphi$. Thus $B$ is Fredholm of
index zero, and it suffices to characterize the equality $BB^*=I$.

Set $u=(\lambda I-S)e$. Since $T^*x=S^*x$ for $x\in u^\perp$,
the identity $I-SS^*=k\otimes k$ gives
\[
 \ip{(I-BB^*)Qx}{Qx}
 =|\ip xk|^2-(1-|\lambda|^2)|\ip xe|^2,\qquad x\in u^\perp.
\]
As $\ip ue=\Delta\ne0$, $\K=u^\perp\dotplus\C e$ and
$Q(u^\perp)=e^\perp$. Hence $BB^*=I$ exactly when the right-hand
side vanishes on $u^\perp$. By polarization, this means that the
orthogonal projections of $k$ and $e$ onto $u^\perp$ satisfy
$P_{u^\perp}k=\gamma P_{u^\perp}e$ with
$|\gamma|^2=1-|\lambda|^2$, which is \eqref{eq:common-defect-line}.

Equation~\eqref{eq:common-defect-line} gives $k\in\spanop\{e,Se\}$.
If $e\in\C k$, the line is the kernel line at zero. Otherwise
Sarason's analysis of this relation identifies $\C e$ as one of the
stated kernel lines (see \cite[proof of Theorem~5.1, pp.~503--504]{Sa07}).
\end{proof}

Bessonov describes the kernel lines in Clark coordinates. If
$e\notin\C k$ and $k\in\spanop\{e,Se\}$, then
\eqref{eq:clark-general} and \eqref{eq:clark-model} imply
$\zeta F\subset F+\C\,1$ for $F=(V_\alpha^\varphi)^*(\C e)$.
Lines supported on a Clark atom
give the corresponding boundary kernels. The other lines give the
remaining kernels in Lemma~\ref{lem:common-defect}
(see \cite[Propositions~2.5--2.7 and~4.1]{Bes14}).

\section{Kernel lines and the classification of normal perturbations}\label{sec:families}

We first determine the eigenvalues that can occur on a kernel line
when the complementary block is unitary. At a zero of $\varphi$
the same problem leads to a splitting of the model space.

\begin{proposition}\label{thm:kernel-family}
Let $d\ge2$, let $w\in\D\cup\ADC(\varphi)$, and let $e$ be either
$\kw/r_w$ or $\tkw/r_w$. Put $s=\ip{Se}e$. If $\varphi(w)\ne0$,
the values $\lambda\in\D\setminus\{s\}$ for which $B_{e,\lambda}$
is unitary are precisely the points of $\D$ satisfying
\begin{align}
 |b_w(\lambda)|&=|\varphi(w)| &&\text{if }w\in\D,\label{eq:interior-circle}\\
 \left|\lambda-\frac{r_w^2}{1+r_w^2}w\right|
 &=\frac1{1+r_w^2} &&\text{if }w\in\ADC(\varphi).\label{eq:boundary-circle}
\end{align}
If $\varphi(w)=0$, then $s=w$, and $B_{e,\lambda}$ is nonunitary
for every $\lambda\in\D\setminus\{s\}$.
\end{proposition}
\begin{proof}
Take $e=\kw/r_w$ and write $s=\ip{Se}e$. The identity
$(I-\bar w S)\kw=k$ gives
\[
 k=r_w(1-\bar w\lambda)e+r_w\bar w(\lambda I-S)e .
\]
Since $d\ge2$, no $S$-invariant line contains the cyclic vector $k$.
Hence $e$ and $(\lambda I-S)e$ are independent. For $\lambda\ne s$,
Lemma~\ref{lem:common-defect} gives
\begin{equation}\label{eq:kernel-circle-test}
 B_{e,\lambda}\ \text{is unitary}
 \quad\Longleftrightarrow\quad
 r_w^2|1-\bar w\lambda|^2=1-|\lambda|^2 .
\end{equation}
For $w\in\D$, \eqref{eq:kernel-norm} turns the right-hand side of
\eqref{eq:kernel-circle-test} into \eqref{eq:interior-circle}.
At a zero of $\varphi$ this requires $\lambda=w$. Lemma~\ref{lem:eigenvectors}
gives $S^*e=\bar w e$, hence $s=w$, which excludes every
$\lambda\in\D\setminus\{s\}$. For $|w|=1$, completing the
square gives \eqref{eq:boundary-circle}.

For $t=\varphi(w)\ne0$, the identity $S^*e=\bar w e-\bar t q/r_w$
shows that $b=QS^*e\ne0$, since otherwise the $S^*$-invariant line
$\C e$ would contain the cyclic vector $q$. Thus $s$ lies on neither
circle, by \eqref{eq:defects} and the strict inequality
\[
 1-|s|^2=|k_e|^2+\|b\|^2>|k_e|^2=r_w^2|1-\bar w s|^2 .
\]
Conjugate adjunction gives the assertion on $\C\tkw$, preserving $s$
and $\lambda$.
\end{proof}

The two circles also describe a two-point interpolation problem for
Schur functions $F$.
Equation~\eqref{eq:kernel-circle-test} is the rank-one Pick condition
for $F(w)=\varphi(w)\ne0$, $F(\lambda)=0$, with $|F'(w)|=r_w^2$ at
a boundary node. Indeed, the diagonal entries are $r_w^2$ and
$(1-|\lambda|^2)^{-1}$, and the upper-right entry is $(1-w\bar\lambda)^{-1}$.
The unique interpolant on the circle is a disk automorphism
(see \cite[Theorem~3.3]{ALY17}). For $w\in\D$, the realization of the
whole circle also follows from \cite[\S6.1, (12)--(13)]{GP06} and
\cite[(2.1)]{BNN}.

At a zero $w$ write $\varphi=b_w\psi$. The decomposition
$\K=\C e_w\oplus b_w\mathcal Q_\psi$ gives an explicit test for which
operators may act on the second summand.

\begin{proposition}\label{thm:zero-splitting}
Suppose $d\ge2$ and $\varphi=b_w\psi$ for some $w\in\D$. Then $\psi$
is nonconstant, $W_w$ in \eqref{eq:W-intro} is unitary, and
\begin{equation}\label{eq:zero-block}
 W_w^*S W_w
 =\begin{pmatrix}
 w&0\\ \sqrt{1-|w|^2}\,k_0^\psi&S_\psi
 \end{pmatrix}.
\end{equation}
For each $\alpha\in\T$ there is a normal operator $N$ of defect rank
one satisfying
\begin{align}
 N&=W_w(wI_{\C}\oplus U_\alpha^\psi)W_w^*,\label{eq:zero-N}\\
 W_w^*(N-S)W_w&=(0,k_0^\psi)\otimes
 \left(-\sqrt{1-|w|^2},\,\overline{\tau_\psi(\alpha)}
                      \,\widetilde k_0^\psi\right).\label{eq:zero-R}
\end{align}
Its companion $N^\natural$ has reducing eigenline $\C\tkw$ at $w$.
More generally, for $L\in\B(\mathcal Q_\psi)$,
\begin{equation}\label{eq:zero-range-test}
 \rank\bigl(W_w(wI_{\C}\oplus L)W_w^*-S\bigr)=1
 \quad\Longleftrightarrow\quad \ran(L-S_\psi)\subseteq\C k_0^\psi .
\end{equation}
\end{proposition}
\begin{proof}
The decomposition $\K=\mathcal Q_{b_w}\oplus b_w\mathcal Q_\psi
=\C e_w\oplus b_w\mathcal Q_\psi$ gives the unitarity of $W_w$ and,
since $d\ge2$, shows that $\psi$ is nonconstant. Put
$\ell=\sqrt{1-|w|^2}$. Projecting $ze_w=we_w+\ell b_w$ onto $\K$
gives $Se_w=we_w+\ell b_w k_0^\psi$, while
$S(b_w f)=b_w S_\psi f$ for $f\in\mathcal Q_\psi$. These identities
give \eqref{eq:zero-block}.

The difference $(wI_{\C}\oplus L)-W_w^*SW_w$ has a single nonzero
block row $(-\ell k_0^\psi,L-S_\psi)$. Its first column gives
\eqref{eq:zero-range-test}. For $L=U_\alpha^\psi$,
\eqref{eq:clark-general} gives \eqref{eq:zero-R}, and $|w|<1$ gives
defect rank one. Conjugation maps $\C e_w$ onto $\C\tkw$.
\end{proof}

The conjugate-kernel realization also follows from Stampfli's construction
(see \cite[Theorem~2]{St84} and \cite[\S3]{ABK11}).
Compressing his splitting on
$\mathcal Q_\psi\oplus\psi H^2$ to
$\mathcal Q_\psi\oplus\psi\mathcal Q_{b_w}$ gives $U_\alpha^\psi\oplus
wI$ with scalar line $\C\psi e_w=\C\tkw$. The parameter $\alpha$
is preserved under conjugate adjunction since
$C_\varphi|_{\mathcal Q_\psi}=b_w C_\psi$ and
$C_\psi(U_\alpha^\psi)^*C_\psi=U_\alpha^\psi$.

Proposition~\ref{prop:defect-bounds} restricts the possible defect ranks,
and Lemma~\ref{lem:schur} recovers the perturbation from a reducing
eigenline when $\lambda\ne\ip{Se}e$. For $r=1<d$,
Lemma~\ref{lem:common-defect} and Proposition~\ref{thm:kernel-family}
give the circle families in that case, while Lemma~\ref{lem:eigenvectors}
and Proposition~\ref{thm:zero-splitting} give the splittings at zeros
when $\lambda=\ip{Se}e$.

\begin{proof}[Proof of Theorem~\ref{thm:classification}]
If $r=0$, normality makes $N$ unitary, and
Proposition~\ref{prop:normality-test}\textup{(ii)} gives
\textup{(i)}. If $d=1$, then $S=wI$ at the unique zero $w$ of
$\varphi$. A scalar $\lambda I$ has rank-one difference from $S$
exactly when $\lambda\ne w$, and it has full defect exactly when
$|\lambda|\ne1$. This proves \textup{(ii)}.

For \textup{(iii)}, suppose $r=1<d$ and choose a unit vector $e$
spanning $\ran D$. Proposition~\ref{prop:defect-bounds} gives
$D\ge0$ and $N=\lambda I_{\C e}\oplus U$ with $U$ unitary.
Since $De=(1-|\lambda|^2)e\ne0$, we have $\lambda\in\D$.
Put $s=\ip{Se}e$.

If $\lambda\ne s$, Lemmas~\ref{lem:schur} and~\ref{lem:common-defect}
give $N=S+R_{e,\lambda}$ and one of the listed kernel lines.
Proposition~\ref{thm:kernel-family} excludes the zeros of $\varphi$
and gives precisely the circles in \textup{(iii)(a),(b)}.

If $\lambda=s$, the upper-left entry of $N-S=u\otimes v$ relative
to $\C e\oplus e^\perp$ vanishes. Hence $e\perp u$ or $e\perp v$,
so $S^*e=\bar\lambda e$ or $Se=\lambda e$, respectively.
Lemma~\ref{lem:eigenvectors} gives a zero $w=\lambda$ of $\varphi$
and, up to conjugate adjunction, $\C e=\C e_w$. By \eqref{eq:zero-range-test}
the unitary $L$ on $\mathcal Q_\psi$ satisfies
$\ran(L-S_\psi)\subseteq\C k_0^\psi$. Since $S_\psi$ has nonzero
defect, the difference has rank one. Applying
Proposition~\ref{prop:normality-test}\textup{(ii)} to $S_\psi$ gives
$L=U_\alpha^\psi$, as in \textup{(iii)(c)}.
Conversely, Propositions~\ref{thm:kernel-family} and~\ref{thm:zero-splitting}
give a normal perturbation of defect rank one for each choice in \textup{(iii)}.

It remains to consider $r\ge2$. Proposition~\ref{prop:defect-bounds}
then gives $\ker D=\{0\}$ and $d=r\in\{2,3\}$.
For \textup{(iv)}, let $d=2$ and choose a unit eigenvector $e$ of $N$
with eigenvalue $\lambda$. Its line reduces $N$. If $\lambda\ne\ip{Se}e$, Lemma~\ref{lem:schur} gives
$N=S+R_{e,\lambda}$. Otherwise $\lambda$ is a zero of $\varphi$ and
\eqref{eq:zero-range-test} gives the zero splitting, up to conjugate
adjunction. Conversely, both constructions give rank-one perturbations
with two scalar blocks. Full defect means that both scalars lie off $\T$.

For \textup{(v)}, suppose $d=r=3$. The inertia bounds give
$(n_+,n_-)=(2,1)$. Thus $N$ has a simple exterior eigenvalue $\mu$.
Choose a unit eigenvector $e$ at $\mu$. Since $|\ip{Se}e|\le1<|\mu|$, Lemma~\ref{lem:schur} gives
$N=S+R_{e,\mu}$. Conversely, if $|\mu|>1$ and $B_{e,\mu}$ is normal,
then $S+R_{e,\mu}=\mu I_{\C e}\oplus B_{e,\mu}$ is normal and
noncontractive. Proposition~\ref{prop:defect-bounds} gives $\ker D=\{0\}$,
so $r=3$.
\end{proof}

\section{Attainable defect ranks and low-dimensional spectra}\label{sec:lowdim}

To determine which defect ranks occur for each fixed $\varphi$, we
make the complementary block in Theorem~\ref{thm:classification}\textup{(iv),(v)}
explicit. In dimension three this also allows a zero of $\varphi$ and
an exterior eigenvalue to be prescribed simultaneously.

\begin{corollary}\label{thm:finite-classification}
In \textup{(i)} and \textup{(ii)}, let $e\in\K$ be a unit vector and
use the notation of \eqref{eq:block-data}.
\begin{enumerate}[label=\textup{(\roman*)}]
\item Suppose $d=2$ and $\lambda\notin\T\cup\{s\}$. Then
$S+R_{e,\lambda}$ is normal with eigenvalues $\lambda$ and
$\nu=\operatorname{tr}S-s+\ip c b/(\lambda-s)$.
Its defect has rank two if and only if $|\nu|\ne1$.
\item Suppose $d=3$ and $|\mu|>1$. Write
$B_{e,\mu}=\left(\begin{smallmatrix}x&y\\z&t\end{smallmatrix}\right)$
in an orthonormal basis of $e^\perp$. Then $S+R_{e,\mu}$ is normal
with defect rank three if and only if
\begin{equation}\label{eq:finite-normality-intro}
 |y|=|z|,\qquad (\overline x-\overline t)y=(x-t)\overline z .
\end{equation}
\item Suppose $d=3$, fix a zero $w$ of $\varphi=b_w\psi$, and let
$|\mu|>1$. There is a unique normal operator $N$ with
$\rank(N-S)=1$, $Ne_w=we_w$, and $\mu\in\sigma(N)$.
In an orthonormal basis of $\mathcal Q_\psi$ with first vector
$k_0^\psi/\norm{k_0^\psi}$, let $(c_0,d_0)$ be the second row of
$S_\psi$. Then $N=W_w(wI_{\C}\oplus L)W_w^*$, where
\begin{equation}\label{eq:prescribed-zero-exterior}
 \xi=\mu-d_0,\qquad \nu=d_0-\frac{|c_0|^2}{\bar\xi},\qquad
 L=\begin{pmatrix}\mu+\nu-d_0&(\xi/\bar\xi)\overline{c_0}\\
                   c_0&d_0\end{pmatrix}.
\end{equation}
The eigenvalues of $N$, counted with multiplicity, are $w,\mu,\nu$,
with $|\nu|<1$. The operator for the conjugate-kernel line is
$N^\natural$.
\end{enumerate}
\end{corollary}

\begin{proof}
Taking the trace of the complementary block in \eqref{eq:block-N}
gives \textup{(i)}. By Theorem~\ref{thm:classification}\textup{(v)},
\textup{(ii)} amounts to normality of $B_{e,\mu}$. Equating the
diagonal and upper-right entries of $B_{e,\mu}^*B_{e,\mu}$ and
$B_{e,\mu}B_{e,\mu}^*$ gives \eqref{eq:finite-normality-intro}.

For \textup{(iii)}, normality makes $\C e_w$ reducing, so
$W_w^*NW_w=wI_{\C}\oplus L$. Equation~\eqref{eq:zero-range-test}
fixes the second row of $L$. Cyclicity of $k_0^\psi$ gives
$c_0\ne0$, so a normal $L$ has distinct eigenvalues. The second row
of the contraction $S_\psi$ satisfies $|d_0|^2\le1-|c_0|^2<1$.
The criterion of Bierly, Garcia and Horn (see \cite[Theorem~10.1(a)]{BGH25}),
applied to $L^*$ on the second basis vector with target eigenvalues
$\bar\mu,\bar\nu$, gives a normal $L$ with the prescribed row precisely when
\[
 (\mu-d_0)\overline{(\nu-d_0)}=-|c_0|^2 .
\]
This gives the stated $\nu\ne\mu$. The trace $\mu+\nu$ and determinant
$\mu\nu$ then determine the first row of $L$ uniquely as in
\eqref{eq:prescribed-zero-exterior}. Since $N$ is noncontractive,
Proposition~\ref{prop:defect-bounds} gives $r=3$ and $(n_+,n_-)=(2,1)$.
Hence $\nu\in\D$.
Conjugate adjunction takes $\C e_w$ to $\C\tkw$.
\end{proof}

Proposition~\ref{prop:defect-bounds} supplies the restrictions on the
inertia of $D$. To show that each admissible pair occurs for a fixed
$\varphi$, we use the families in Theorem~\ref{thm:classification}
and, in dimension three, the perturbation with prescribed eigenvalues
from Corollary~\ref{thm:finite-classification}\textup{(iii)}.

\begin{proof}[Proof of Theorem~\ref{thm:rigidity}]
Proposition~\ref{prop:defect-bounds} gives the inertia bounds and
$r\le3$. For normal $N$, if $r\ge2$ or $\|N\|>1$, the same
proposition forces $\ker D=\{0\}$, so $d=r\le3$. If $r<d$, it gives
unitarity on $\ker D$. For $r=0$ this is all of $\K$, and for $r=1$
the orthogonal complement is the scalar summand in
Theorem~\ref{thm:classification}\textup{(iii)}, giving
\eqref{eq:unitary-plus-one}. If $r=d$, every eigenvalue $\lambda$ of
$N$ contributes to the inertia of $D$ according to the sign of
$1-|\lambda|^2$. The bounds $n_+\le2$, $n_-\le1$ and the equality
$n_++n_-=d$ give the pairs in the table.

For each fixed $\varphi$, a Clark unitary realizes $r=0$. For $d\ge2$, any $w\in\D$ with
$\varphi(w)\ne0$ gives $r=1$ by Proposition~\ref{thm:kernel-family}.
If $d\in\{1,2,3\}$, fix a zero $w$ of $\varphi$. For $d=1$, choosing
$\lambda\in\D\setminus\{w\}$ or $|\lambda|>1$ gives either sign
of the defect. For $d=2$, choosing the complementary scalar in
Theorem~\ref{thm:classification}\textup{(iv)(b)} inside $\D$ or
outside $\overline\D$ gives both full-defect distributions.
For $d=3$, Corollary~\ref{thm:finite-classification}\textup{(iii)}
realizes inertia $(2,1)$ with the prescribed eigenvalues $w$ and $\mu$
for any $|\mu|>1$.
\end{proof}

The next two examples exhibit the change from defect rank one to three
for $\varphi(z)=z^3$ and both full-defect inertia pairs for
$\varphi(z)=z^2$. To compute their projections and scalar measures,
we use the finite-dimensional spectral theorem. The distinct eigenvalues
$\lambda_1,\ldots,\lambda_m$ give the usual spectral resolution
\begin{equation}\label{eq:spectral-finite-intro}
 P_j=\prod_{i\ne j}\frac{N-\lambda_i I}{\lambda_j-\lambda_i},
 \qquad E_N(B)=\sum_{\lambda_j\in B}P_j,\qquad
 \mu_h^N=\sum_j\|P_jh\|^2\delta_{\lambda_j}.
\end{equation}

\begin{example}\label{ex:three}
For $\varphi(z)=z^3$ and $t\in\R$, take $R_t=(1+tz-z^2)\otimes z$.
In the basis $(1,z,z^2)$,
\begin{equation}\label{eq:three-matrix}
 N_t=S_{z^3}+R_t=\begin{pmatrix}0&1&0\\1&t&0\\0&0&0\end{pmatrix}.
\end{equation}
This self-adjoint matrix has eigenvector $z^2$ at zero. Its other
eigenvalues and normalized eigenvectors are
\[
 \lambda_\pm=\frac{t\pm\sqrt{t^2+4}}2,
 \qquad p_\pm=\frac{1+\lambda_\pm z}{\sqrt{1+\lambda_\pm^2}}.
\]
The spectral projections at $0,\lambda_+,\lambda_-$ are respectively
$z^2\otimes z^2$, $p_+\otimes p_+$ and $p_-\otimes p_-$.
For $h=(1+z^2)/\sqrt2$, they give
\[
 \mu_h^{N_t}=\frac12\delta_0+
        \sum_{\varepsilon\in\{+,-\}}
          \frac1{2(1+\lambda_\varepsilon^2)}\delta_{\lambda_\varepsilon}.
\]
Since $\lambda_+\lambda_-=-1$ and $\lambda_++\lambda_-=t$,
for $t\ne0$ one root lies in $\D$ and the other outside
$\overline\D$. The defect has inertia $(2,1)$. At $t=0$ the roots
are $\pm1$ and the defect has rank one.
\end{example}

\begin{example}
\label{ex:two-full}
On $\mathcal Q_{z^2}$, $N_0=0$ has defect inertia $(2,0)$, with
$N_0-S_{z^2}=-z\otimes1$, $I-N_0^*N_0=I$ and $E_{N_0}(B)=\chi_B(0)I$.
For the other distribution take
\[
 N_1=\begin{pmatrix}0&1\\1&1\end{pmatrix}
     =S_{z^2}+(1+z)\otimes z.
\]
This is the two-dimensional block of \eqref{eq:three-matrix} at $t=1$.
Its eigenvalues $(1\pm\sqrt5)/2$ give defect inertia $(1,1)$, and its
spectral projections are the corresponding $p_\pm\otimes p_\pm$ from
Example~\ref{ex:three}.
\end{example}

One may instead fix the hyperplane on which a perturbation agrees
with $S$ and ask which normal extensions are possible. In dimension
three a suitable choice of hyperplane admits extensions of arbitrarily
large norm.

\begin{remark}\label{rem:hyperplane}
Fix a hyperplane $E\subset\K$ and seek a normal extension $N$ of
$S|_E$ on $\K$. For $d\ge2$ the difference $N-S$ has rank one
because $S$ is nonnormal. If $d=2$ and $E=\C x$, an extension
with spectrum in $\{\lambda,\mu\}$, $\lambda\ne\mu$, exists precisely
when $(S-\lambda I)x\perp(S-\mu I)x$ (see \cite[Theorem~10.1(a)]{BGH25}).

For $d=3$ the spectrum lies on a circle or a line. On a circle of
center $a$ and radius $\rho>0$, $N=aI+\rho U$, where $U$ extends
$(S-aI)|_E/\rho$ unitarily. This is possible precisely when
$P_E(S-aI)^*(S-aI)|_E=\rho^2 I_E$. The rank-two numerical range
theorem gives $\rho$ as the middle singular value of $S-aI$ and
describes all such planes $E$ (see \cite[Theorem~2.4 and \S4]{CKZ06}).
On a line $\theta(\R+ih)$, $\theta\in\T$, the condition becomes
$P_E\Ima(\bar\theta S)|_E=hI_E$. Then $h$ is the middle eigenvalue
of $\Ima(\bar\theta S)$, and a Hermitian extension of
$(\bar\theta S-ihI)|_E$ has one free real diagonal entry.

For example, take $\theta=1$ and let $h$ be the middle eigenvalue
of $\Ima S$. Then $\Ima S-hI$ has at most one eigenvalue of either
sign. By the criterion of Del Corso, Poloni, Robol and Vandebril
(see \cite[\S5]{DPRV19}),
$S-ihI=H+R$ with $H=H^*$ and $\rank R=1$, since $S$ is nonnormal.
For $E=\ker R$, each $H+tP_{E^\perp}+ihI$, $t\in\R$, is a normal
extension of $S|_E$, and their norms are unbounded. For normal
augmentations, see \cite{IE98} and \cite[Theorem~3.2]{RSBrandts11}.
\end{remark}

\section{Clark models and spectral measures}\label{sec:spectral}

After the full-defect constructions of Section~\ref{sec:lowdim}, we
return to the defect line of Theorem~\ref{thm:classification}\textup{(iii)}
and the unitary operator on its orthogonal complement. We use the
block formulas \eqref{eq:block-N} and \eqref{eq:zero-N},
together with the Clark transform and atom formula of
Lemma~\ref{lem:clark-model}, to identify its model space and parameter.

\begin{proof}[Proof of Theorem~\ref{thm:explicit-spectral}]
First take $e=k_w^\varphi/r_w$ and write $t=\varphi(w)$,
$s=\ip{Se}e$ and $B=N|_{e^\perp}$. It suffices to construct a
unitary multiplier $M_h:\mathcal Q_\psi\to e^\perp$ such that
$M_h^*BM_h=U_\alpha^\psi$. Then $M_hV_\alpha^\psi$ gives the
isometry $\Omega$ in \eqref{eq:spectral-model-intro}.

For $w\in\D$, the inner function $\theta=b_t\circ\varphi$ vanishes
at $w$. Write $\theta=b_w\psi$, with
\begin{equation}\label{eq:spectral-interior-inner}
 \psi=\frac{b_t\circ\varphi}{b_w}.
\end{equation}
This is the first Schur iterate at $w$ (see \cite{BKLO11} and
\cite[formula~(3)]{Bu24}). Up to a unimodular constant, it is the inner factor
of $\widetilde k_w^\varphi$ identified in \cite[Example~13]{GP06}.
At $w=0$ it also agrees, up to a unimodular
constant, with the characteristic function of each of the compressions
of $S$ to $k^\perp$ and $q^\perp$ (see \cite[Proposition~6.8]{AGT08}).
If $t=0$, then $\lambda=w$. The splitting \eqref{eq:zero-N} gives
$e^\perp=b_w\mathcal Q_\psi$ and $B=M_{b_w}U_\alpha^\psi M_{b_w}^*$,
with the same $\alpha$ as in that splitting.

Suppose $t\ne0$. The Crofoot unitary
$Jf=\sqrt{1-|t|^2}\,f/(1-\bar t\varphi)$ maps $\K$ onto
$\mathcal Q_\theta$ and sends $e$ to the normalized kernel $e_w$
of $\mathcal Q_{b_w}$ (see \cite[Theorem~10(a)]{Cr94} and
\cite[Lemma~13.2]{Sa07}). Hence multiplication by
$h=b_w(1-\bar t\varphi)/\sqrt{1-|t|^2}$, given by $hg=J^*(b_wg)$,
is unitary from $\mathcal Q_\psi$ onto $e^\perp$. To identify the
operator in these coordinates, we conjugate $S$ by $J$. Sarason's formula
for the inverse Crofoot map (see \cite[Lemma~13.3]{Sa07}) gives
\[
 JSJ^*=S_\theta+\gamma k_0^\theta\otimes\widetilde k_0^\theta,\qquad
 \gamma=-\frac{t}{1+t\overline{\theta(0)}} .
\]
Put $p=\psi(0)$ and $\ell=\sqrt{1-|w|^2}$. In the coordinates of
\eqref{eq:zero-block} the two defect vectors are
$(\ell,-\bar w k_0^\psi)$ and $(\ell p,\widetilde k_0^\psi)$
by \eqref{eq:kq}, so $s=w+\gamma\ell^2\bar p$.
Proposition~\ref{thm:kernel-family} gives $\lambda\ne s$, and
\eqref{eq:block-N} yields
\[
 M_h^*BM_h=S_\psi+\tau k_0^\psi\otimes\widetilde k_0^\psi,\qquad
 \tau=\frac{\gamma(1-\bar w\lambda)}{\lambda-s}.
\]
By the circle condition $|b_w(\lambda)|=|t|$, the number
\begin{equation}\label{eq:spectral-interior-phase}
 \alpha=-\frac{t}{b_w(\lambda)}
\end{equation}
belongs to $\T$. Since $\theta(0)=-wp$, we have
$\tau^{-1}+\bar p=b_w(\lambda)(\gamma^{-1}-\bar w\bar p)
=-b_w(\lambda)/t=\alpha^{-1}$. Hence $M_h^*BM_h=U_\alpha^\psi$
by \eqref{eq:clark-general}. Thus for every interior point, including
a zero of $\varphi$, the isometry is
\begin{equation}\label{eq:spectral-interior-map}
 \Omega=M_hV_\alpha^\psi,\qquad
 h=\frac{1-\overline t\varphi}{\sqrt{1-|t|^2}}\,b_w .
\end{equation}

Now let $w\in\ADC(\varphi)$. By \eqref{eq:clark-transform} and
\eqref{eq:clark-atom}, $V_t^\varphi\chi_{\{w\}}=e/r_w$.
Thus $V_t^\varphi$ maps the functions supported off $w$ onto
$e^\perp\ne\{0\}$. Removing the atom at $w$ leaves positive mass,
so we may put
\begin{equation}\label{eq:spectral-boundary-residual}
 M=\sigma_t^\varphi(\T)-r_w^{-2}>0,\qquad
 \rho=\frac{\sigma_t^\varphi-r_w^{-2}\delta_w}{M}.
\end{equation}
The singular probability measure $\rho$ determines an inner function
$\psi$ with $\psi(0)=0$ and $\sigma_1^\psi=\rho$ by the Herglotz
formula below. To identify the Clark parameter of $B$, put
$c_t=1-\overline{\varphi(0)}t$ and use $\lambda\ne s$ from
Proposition~\ref{thm:kernel-family} to define $\alpha$ by
\begin{equation}\label{eq:spectral-boundary-inner}
 \begin{gathered}
 H_\rho(z)=\int_\T\frac{\zeta+z}{\zeta-z}\,d\rho(\zeta),\qquad
 \psi=\frac{H_\rho-1}{H_\rho+1},\\
 \alpha=1+c_tM\frac{w-\lambda}{\lambda-s}.
 \end{gathered}
\end{equation}
For $g\in L^2(\rho)$ let $\widehat g$ be its extension by zero at $w$.
The map $Z:L^2(\rho)\to e^\perp$ and multiplier $h_w$ given by
\[
 Zg=\frac{c_t}{|c_t|\sqrt M}\,V_t^\varphi\widehat g,\qquad
 h_w=\frac{c_t\sqrt M}{|c_t|}\frac{1-\overline t\varphi}{1-\psi}
\]
satisfy $Z=M_{h_w}V_1^\psi$ by \eqref{eq:clark-transform}, as in
the isometric multiplier construction of Garcia, Martin and Ross in
\cite[Example~8.8]{GMaR16} (cf.~\cite[Corollary~7.6]{FHR17}).
By \eqref{eq:spectral-boundary-residual}, $Z$ is unitary and intertwines
$M_\zeta$ with $U_0=U_t^\varphi|_{e^\perp}$. Hence $M_{h_w}$ carries
$U_1^\psi$ to $U_0$ and $1$ to $Z1$.

It remains to determine how the complementary block $B$ differs
from $U_0$. Write $k'=(I-e\otimes e)k$. The identity
$U_t^\varphi q=(t-a)k/c_t=t\overline{c_t}\,k/c_t$ and
\eqref{eq:clark-general} give
$S=[I-(k\otimes k)/\overline{c_t}](wI_{\C e}\oplus U_0)$.
The upper-left entry of $U_t^\varphi-S$ is $w-s$, so the rank-one
completion \eqref{eq:block-N} takes the form
\[
 B=\left[I+\frac{w-\lambda}{(\lambda-s)\overline{c_t}}\,
               (k'\otimes k')\right]U_0
  =[I+(\alpha-1)(Z1\otimes Z1)]U_0 .
\]
The second equality follows from $k'=|c_t|\sqrt M\,Z1$ and
\eqref{eq:spectral-boundary-inner}. Since $Z1$ is a unit vector,
unitarity of $B$ gives $|\alpha|=1$, and $w\ne\lambda$ gives
$\alpha\ne1$. As $\psi(0)=0$,
$U_\alpha^\psi=[I+(\alpha-1)(1\otimes1)]U_1^\psi$ by
\eqref{eq:clark-general}. Thus $B=M_{h_w}U_\alpha^\psi M_{h_w}^*$
and the required isometry is
\begin{equation}\label{eq:spectral-boundary-map}
 \Omega=M_{h_w}V_\alpha^\psi=Z(V_1^\psi)^*V_\alpha^\psi .
\end{equation}

Finally, let $\mathcal C_\sigma g=\overline g$ on $L^2(\sigma_\alpha^\psi)$.
Since $\mathcal C_\sigma M_\zeta^*\mathcal C_\sigma=M_\zeta$, conjugate
adjunction in \eqref{eq:spectral-model-intro} gives the model for
$N^\natural$ with $e^\natural=C_\varphi e$,
$\Omega^\natural=C_\varphi\Omega\mathcal C_\sigma$ and the same
$\lambda,\psi,\alpha$. This also covers the conjugate-kernel line.
\end{proof}

\Needspace{7\baselineskip}
The model also determines a scalar measure for a cyclic vector and
transports the spectral projections to the companion.

\begin{corollary}\label{cor:spectral-companion}
Under the hypotheses and in the notation of Theorem~\ref{thm:explicit-spectral},
for every Borel set $\Delta\subseteq\C$ and every $h\in\K$,
\begin{equation}\label{eq:spectral-companion-intro}
 E_{N^\natural}(\Delta)=C_\varphi E_N(\Delta)C_\varphi,\qquad
 \mu_h^{N^\natural}=\mu_{C_\varphi h}^{N}.
\end{equation}
The vector $e+\Omega1$ is cyclic for the pair $N,N^*$ and
\begin{equation}\label{eq:spectral-cyclic-intro}
 \mu_{e+\Omega1}^N=\delta_\lambda+\sigma_\alpha^\psi .
\end{equation}
\end{corollary}
\begin{proof}
Substituting $e^\natural=C_\varphi e$ and
$\Omega^\natural=C_\varphi\Omega\mathcal C_\sigma$ into
\eqref{eq:spectral-pvm-intro} gives \eqref{eq:spectral-companion-intro}.
In $L^2(\delta_\lambda+\sigma_\alpha^\psi)$ the vector $e+\Omega1$
corresponds to the constant function $1$, which gives
\eqref{eq:spectral-cyclic-intro}. Polynomials in $\zeta,\bar\zeta$ are
uniformly dense in $C(\{\lambda\}\cup\T)$ by Stone--Weierstrass and
hence dense in this $L^2$ space.
\end{proof}

In the splitting \eqref{eq:zero-N}, the scalar measure of
$W_w(\xi,h_\alpha^\psi)$ is $|\xi|^2\delta_w+\sigma_\alpha^\psi$.
Examples~\ref{ex:monomial} and~\ref{ex:infinite} give explicit measures
for this splitting at $w=0$. In the first example we take
$\varphi(z)=z^n$ with $n\ge2$. The unitary summand has a finite Fourier
basis, and the perturbation lies outside the space of truncated
Toeplitz operators. In the second example a singular
inner factor gives a Clark measure with infinitely many atoms
accumulating at a point of zero mass.

\begin{example}
\label{ex:monomial}
For $\varphi(z)=z^n$, $n\ge1$, and $\alpha\in\T$, the Clark unitary
shifts the monomial basis cyclically, sending $z^{n-1}$ to $\alpha$.
The normalized eigenvectors and the Clark measure
(see \cite[Example~5.1]{RossLENS}) are
\[
 p_\zeta^{(n)}=\frac1{\sqrt n}\sum_{j=0}^{n-1}\overline\zeta^{\,j}z^j,
 \quad \zeta^n=\alpha,\qquad
 \mu_1^{U_\alpha}=\frac1n\sum_{\zeta^n=\alpha}\delta_\zeta.
\]
For $n\ge2$ take
\begin{equation}\label{eq:monomial-R}
 R=z\otimes(-1+\overline\alpha z^{n-1}),\qquad N=S_{z^n}+R.
\end{equation}
Here $N1=0$ and $N$ shifts $z,\ldots,z^{n-1}$ cyclically, sending
$z^{n-1}$ to $\alpha z$. Hence $N$ is normal with defect rank one.
With $p_\zeta=z p_\zeta^{(n-1)}$, $\zeta^{n-1}=\alpha$, we obtain
\begin{equation}\label{eq:monomial-pvm}
 E_N(B)=\chi_B(0)(1\otimes1)
       +\sum_{\zeta^{n-1}=\alpha}\chi_B(\zeta)
                                     (p_\zeta\otimes p_\zeta).
\end{equation}
For $h=(1+z)/\sqrt2$, the scalar measure is
\[
 \mu_h^N=\frac12\delta_0+
                \frac1{2(n-1)}\sum_{\zeta^{n-1}=\alpha}\delta_\zeta.
\]
The first subdiagonal begins with $0,1$ for $n\ge3$, and for $n=2$ the
diagonal is $0,\alpha$. Each case rules out truncated Toeplitz membership
by the matrix criterion for $\mathcal Q_{z^n}$ (see \cite[Section~1]{Sa07}).
\end{example}

\begin{example}
\label{ex:infinite}
Fix $s>0$ and put
\[
 \psi_s(z)=\exp\left(-s\frac{1+z}{1-z}\right),
 \qquad \varphi(z)=z\psi_s(z).
\]
Since $\psi_s$ is singular inner, the space
$\mathcal Q_\varphi=\C1\oplus z\mathcal Q_{\psi_s}$ is infinite dimensional.
Write
\[
 b=\psi_s(0)=e^{-s},\qquad
 k_\psi=1-b\psi_s,\qquad q_\psi=(\psi_s-b)/z.
\]
For $\alpha=e^{i\beta}\in\T$ with $\beta\in\R$, set
$\tau=\alpha/(1-b\alpha)$ and
\[
 R=zk_\psi\otimes(-1+\overline\tau\,zq_\psi).
\]
Under $(\xi,f)\mapsto\xi+zf$, Proposition~\ref{thm:zero-splitting}
identifies $N=S_\varphi+R$ with $0I_{\C}\oplus U_\alpha^{\psi_s}$.

Ross computes the Clark measures for $s=1$ (see \cite[Example~5.3]{RossLENS}).
For general $s>0$, the equation $\psi_s(\zeta)=\alpha$ on
$\T\setminus\{1\}$ gives the points $\zeta_j$ below, each of mass
$1/|\psi_s'(\zeta_j)|=|1-\zeta_j|^2/(2s)$.
The radial limit at $1$ is zero, so these points carry the whole measure
(see \cite[\S11.1]{Sa07}). Thus
\begin{equation}\label{eq:infinite-atoms}
 \sigma_\alpha^{\psi_s}
 =\sum_{j\in\Z}\frac{2s}{s^2+(\beta+2\pi j)^2}\,
                    \delta_{\zeta_j},\qquad
 \zeta_j=\frac{\beta+2\pi j-is}{\beta+2\pi j+is}.
\end{equation}
For $h=1+zk_\psi/(1-b\alpha)$ we obtain
$\mu_h^N=\delta_0+\sigma_\alpha^{\psi_s}$, of total mass $\norm h^2$.
The spectral projections at $0$ and $\zeta_j$ are the orthogonal
projections onto $\C1$ and $\C z k_{\zeta_j}^{\psi_s}$, respectively.
The atoms accumulate at $1$, which has zero mass.
\end{example}

For perturbations specified by $u,v$, a single reference Clark
unitary gives the resolvent through a $2\times2$ matrix. For normal $N$,
residues of the resolvent give the spectral projections off $\T$, and
radial boundary values give the scalar measures on $\T$.

\begin{proposition}\label{prop:resolvent}
Fix $\gamma\in\T$. For arbitrary $u,v\in\K$, set $N=S+u\otimes v$
and let $L,M:\C^2\to\K$ have columns $(u,-\tau_\varphi(\gamma)k)$
and $(v,q)$, respectively.
For $z\in\C\setminus\T$, put
\begin{equation}\label{eq:reference-resolvent}
 R_\gamma(z)=(U_\gamma-zI)^{-1},
 \qquad K(z)=I_2+M^*R_\gamma(z)L.
\end{equation}
Then $N-zI$ is invertible if and only if $\det K(z)\ne0$, in which case
\begin{equation}\label{eq:woodbury}
 (N-zI)^{-1}=R_\gamma(z)-R_\gamma(z)LK(z)^{-1}M^*R_\gamma(z).
\end{equation}

If $N$ is normal, its spectrum off $\T$ consists of $\ell\le3$ distinct
eigenvalues $\lambda_1,\ldots,\lambda_\ell$, the zeros of $\det K$ off
$\T$. Write $P_j=E_N(\{\lambda_j\})$ and $U_0=N|_{\ker D}$, and
extend $E_{U_0}$ by zero on $\ran D$. Then
$P_j=-\operatorname*{Res}_{z=\lambda_j}(N-zI)^{-1}$ and, for every
Borel set $B\subseteq\C$,
\begin{equation}\label{eq:general-pvm}
 E_N(B)=\sum_{j=1}^{\ell}\chi_B(\lambda_j)P_j+E_{U_0}(B\cap\T).
\end{equation}
For $h\in\K$, put $h_0=h-\sum_j P_jh$. The function
\begin{equation}\label{eq:herglotz-general}
 F_{h_0}(z)=\norm{h_0}^2+2z\ip{(N-zI)^{-1}h_0}{h_0}
          =\int_\T\frac{\zeta+z}{\zeta-z}\,d\mu_{h_0}^{U_0}(\zeta)
\end{equation}
extends holomorphically from $\D\setminus\sigma(N)$ to $\D$, and
\begin{align}
 \mu_{h_0}^{U_0}
   &=\underset{\eta\uparrow1}{\mathrm{weak}^*\!\lim}
       \Rea F_{h_0}(\eta\zeta)\,dm(\zeta),\label{eq:boundary-recovery}\\
 \mu_h^N&=\sum_{j=1}^{\ell}\norm{P_jh}^2\delta_{\lambda_j}
                   +\mu_{h_0}^{U_0}.\label{eq:all-scalar}
\end{align}
\end{proposition}

\begin{proof}
Since $N=U_\gamma+LM^*$, factor $N-zI=(U_\gamma-zI)(I+R_\gamma(z)LM^*)$.
The invertibility criterion and \eqref{eq:woodbury} follow from the
Woodbury identity (see \cite{HS81}). To compute $K(z)$ from the
perturbing vectors, write
$R_\gamma(z)=V_\gamma M_{1/(\zeta-z)}V_\gamma^*$. Then the $(i,j)$
entry of $K(z)-I_2$ is
\[
 \int_\T\frac{(V_\gamma^*\ell_j)(\zeta)\,
       \overline{(V_\gamma^*m_i)(\zeta)}}{\zeta-z}\,d\sigma_\gamma(\zeta),
\]
where $\ell_j$ and $m_i$ are the corresponding columns of $L$ and $M$.

By \eqref{eq:defects}, $\ran D\subseteq\spanop\{q,S^*u,v\}$.
If $N$ is normal, the spectral theorem thus identifies the finite-dimensional
range of $D$ with $E_N(\C\setminus\T)\K$, and $U_0$ is unitary. The
restriction to $\ran D$ has at most three distinct eigenvalues.
This gives \eqref{eq:general-pvm} as in
Remark~\ref{rem:count}. The singular part of the resolvent at
$\lambda_j$ is $(\lambda_j-z)^{-1}P_j$, giving the residue formula. On $\ker D$
the spectral theorem for $U_0$ gives the integral in
\eqref{eq:herglotz-general} throughout $\D$. Its real part is the Poisson
integral of $\mu_{h_0}^{U_0}$, whose radial means converge weak-star to
that measure. Formula~\eqref{eq:all-scalar} follows from
\eqref{eq:general-pvm}. Polarization recovers $E_N(B)$ from $\mu_h^N(B)$.
\end{proof}

\section*{Acknowledgements}

Access to ChatGPT was provided by OpenAI through the ChatGPT for
Academic Researchers program.

\section*{Declaration of generative AI and
AI-assisted technologies in the manuscript preparation process}

The authors defined the research focus, formulated the mathematical
problems, and directed the research. During manuscript preparation, they
used ChatGPT (OpenAI, GPT-6 Astra) to discuss proof strategies, search
the literature, and revise the exposition. The authors are responsible
for the mathematical arguments, references, and final text.

\end{document}